\documentclass[11pt,reqno]{amsart}
	\usepackage[hmargin=1in,vmargin=0.94in]{geometry}
	\usepackage{amsmath,amssymb,mathtools,microtype}
	\usepackage{lmodern,amsmath,amssymb,amsthm,mathtools,mathrsfs,microtype,booktabs}
	\usepackage[hidelinks]{hyperref}
	\usepackage{enumitem}
	\usepackage{tikz}
	\usetikzlibrary{arrows.meta,calc}
	\usepackage[hidelinks]{hyperref}
	\hypersetup{pdftitle={A characterization of the Euclidean ball by the surface areas of its central sections},pdfauthor={Dmitry Ryabogin, Kateryna Tatarko, Vladyslav Yaskin and Artem Zvavitch}}
	\newcommand{\R}{\mathbb R}
	
	\newtheorem{theorem}{Theorem}\newtheorem{lemma}[theorem]{Lemma}\newtheorem{corollary}[theorem]{Corollary}
	\theoremstyle{remark}
	\newtheorem*{remark}{Remark}
	\numberwithin{equation}{section}

	\newcommand{\ds}{\,d\sigma}
	\newcommand{\dd}{\,d}
	\newcommand{\rk}{\rho_K}
	\newcommand{\hk}{h_K}
	\newcommand{\grad}{\nabla_S}
	\newcommand{\cR}{\mathcal R}

	\title[The sixth and eighth  Busemann-Petty problems]{Solutions to the sixth and eighth  Busemann-Petty problems in $\mathbb R^3$}
	\author{Dmitry Ryabogin}\address{Department of Mathematical Sciences, Kent State University, Kent, OH 44242, USA}
	\author{Kateryna Tatarko}\address{Department of Pure Mathematics, University of Waterloo, Waterloo, Ontario N2L 3G1, Canada}
	\author{Vladyslav Yaskin}\address{Department of Mathematical and Statistical Sciences, University of Alberta, Edmonton, Alberta T6G 2G1, Canada}
	\author{Artem Zvavitch}\address{Department of Mathematical Sciences, Kent State University, Kent, OH 44242, USA}
	\thanks{D.R. and A.Z. were supported in part by the U.S. National Science Foundation under Grants DMS-2247771 and DMS-2604412. K.T. and V.Y. were supported in part by NSERC}
	
	\thanks{Part of this work was carried out while the authors were participating in the Oberwolfach Research Fellows program. They gratefully acknowledge the institute's support and hospitality.}
	\date{}
	
\begin{document}

\maketitle
\begin{abstract}
For an origin-symmetric convex body $K\subset \mathbb R^n$ we study the 
functional $|K|^{n-1}|(IK)^\circ|$, where $IK$ is its intersection body.
We establish the sharp bound $|K|^2|(IK)^\circ|\le 64/27$ in dimension 3, with equality precisely for centered ellipsoids. An immediate
consequence is the sharp inequality $\max_{u}h_K(u)|K\cap u^\perp|_2\ge
3|K|/4$, which resolves the sixth Busemann-Petty problem in 
$\mathbb R^3$. We also resolve the three-dimensional eighth
Busemann-Petty problem: an origin-symmetric convex body $K\subset \mathbb R^3$ that satisfies 
$f_K(u)=c|K\cap u^\perp|_2^4$ is necessarily an ellipsoid. Here, $c$ is a constant, $f_K$ is the curvature function of $K$.
\end{abstract}

\section{Introduction and notation}

In 1956, Busemann and Petty~\cite{BP1956} posed ten problems on
origin-symmetric convex bodies. The first of these problems, now known as the Busemann-Petty
problem, was resolved in the late 1990s through the efforts
of many mathematicians; see \cite[Chapter 1]{K} for the history of the problem. In this paper we solve the sixth
and eighth problems in $\mathbb R^3$.

Let $n\ge3$. A convex body in $\mathbb R^n$ is a compact convex set
with nonempty interior. We say that $K$ is origin-symmetric if $K=-K$.
We write $\langle\cdot,\cdot\rangle$ for the Euclidean inner
product and $|x|$ for the Euclidean norm of a vector $x$. For a
measurable set $E$, we write $|E|_j$ for its $j$-dimensional volume
and omit the subscript when $j=n$. The Euclidean unit ball and its boundary
are denoted by $B_2^n$ and $S^{n-1}$, respectively, and
$\kappa_n=|B_2^n|=\pi^{n/2}/\Gamma(1+n/2)$.

Let $K$ be an origin-symmetric convex body in $\mathbb R^n$.
For $u\in S^{n-1}$, let $u^\perp$ be the hyperplane through the
origin orthogonal to $u$. We write
\[
h_K(u)=\max_{x\in K}\langle x,u\rangle,\qquad
A_K(u)=|K\cap u^\perp|_{n-1}
\]
for the support function of $K$ and the volume of its central
section perpendicular to $u$, respectively.

Let $C_K(u)$ denote the largest volume of a cone with base $K\cap u^\perp$ and vertex in $K$. Since $K$ is origin-symmetric, the largest possible height of such a cone is $h_K(u)$. Hence
\[
C_K(u)=\frac1n h_K(u)A_K(u).
\]

\medskip
\noindent\textbf{Busemann-Petty Problem 6 (BP6)} \cite[p.~91]{BP1956}.
\emph{Which origin-symmetric convex bodies $K$ in $\mathbb R^n$
	minimize the quantity}
\[
\frac{1}{|K|}\max_{u\in S^{n-1}} C_K(u)
=\frac{1}{n|K|}\max_{u\in S^{n-1}}h_K(u)A_K(u)\,?
\]
 For many classical affine-invariant inequalities in convex geometry, ellipsoids are extremizers, so it is natural to ask whether ellipsoids are minimizers in BP6.
Since $h_{B_2^n}\equiv1$ and $A_{B_2^n}\equiv\kappa_{n-1}$,
the conjectured sharp inequality is
\[
\max_{u\in S^{n-1}}h_K(u)A_K(u)
\ge\frac{\kappa_{n-1}}{\kappa_n}|K|.
\]

Let $d\omega$ denote surface measure on $S^{n-1}$ and let $S_K$
be the surface area measure of $K$. Thus, for a Borel set
$\Omega\subset S^{n-1}$, $S_K(\Omega)$ is the area of the set of
points on $\partial K$ at which the outer unit normal exists and
belongs to $\Omega$. The total mass $S_K(S^{n-1})$ is the surface area of $K$, denoted by $|\partial K|$. If $S_K$ has a continuous density $f_K$ with respect to the spherical surface measure, then $f_K$ is called the
\emph{curvature function} of $K$. For a body with $C^2$ boundary and positive Gaussian curvature, $f_K(u)$ is the reciprocal of the Gaussian curvature at the boundary point with outer unit normal $u$.

\medskip
\noindent\textbf{Busemann-Petty Problem 8 (BP8)} \cite[p.~92]{BP1956}.
\emph{Suppose that an origin-symmetric convex body $K$ in
	$\mathbb R^n$ has curvature function $f_K$ satisfying}
\[
f_K(u)=c\,A_K(u)^{n+1},\qquad u\in S^{n-1},
\]
\emph{for some constant $c>0$. Must $K$ be an ellipsoid?}

\medskip

Both problems are invariant under invertible linear transformations.
Let $T\in GL(n)$ and let
\[
v=\frac{T^{\mathsf T}u}{|T^{\mathsf T}u|} \qquad  \qquad \text{for}\  u\in S^{n-1}.
\]
The support and section functions of $TK$ are given by
\begin{equation}\label{transA}
h_{TK}(u)=|T^{\mathsf T}u|\,h_K(v),\qquad
A_{TK}(u)=\frac{|\det T|}{|T^{\mathsf T}u|}A_K(v);
\end{equation}
see \cite[(2.6)]{Lutwak1991a}.
Consequently,
\[
\frac{C_{TK}(u)}{|TK|}
=\frac{h_{TK}(u)A_{TK}(u)}{n|TK|}
=\frac{h_K(v)A_K(v)}{n|K|}
=\frac{C_K(v)}{|K|}.
\]
Since the map $u\mapsto v$ is a bijection of $S^{n-1}$,
the invariance of BP6 follows.

To see the invariance of BP8, recall the transformation rule for the curvature function (see \cite[Proposition~2.9]{Lutwak1991b} or \cite[Section~2]{ANRY})
\[
f_{TK}(u)=\frac{|\det T|^2}{|T^{\mathsf T}u|^{n+1}}f_K(v).
\]
Thus, if $f_K=cA_K^{n+1}$, then
\[
	f_{TK}(u)
	=\frac{c|\det T|^2}{|T^{\mathsf T}u|^{n+1}}A_K(v)^{n+1}
	=\frac{c}{|\det T|^{n-1}}A_{TK}(u)^{n+1}.
\]
Hence $TK$ also satisfies the equation in BP8, with constant
$c/|\det T|^{n-1}$.

Since the Euclidean unit ball attains the conjectured bound
in BP6 and satisfies the equation in BP8, the same is true
of every ellipsoid centered at the origin.

The fifth problem, which is closely related to BP6, asks whether ellipsoids are the only origin-symmetric convex bodies for which $C_K$ is constant on $S^{n-1}$.
In every dimension $n\ge3$, Alfonseca, Nazarov, Ryabogin and Yaskin~\cite{ANRY} answered the fifth and eighth problems affirmatively for bodies sufficiently close to the Euclidean ball in the Banach--Mazur distance.

\subsection*{The polar intersection-body inequality}

Our solution of BP6 in $\R^3$ is a consequence of a sharp volume inequality for the polar of the intersection body. Let $K$ be an origin-symmetric convex body in $\mathbb R^n$. Recall that the radial function and the polar body of $K$ are defined by
\[
\rho_K(u)=\max\{r\ge0:ru\in K\},\qquad
K^\circ=\{y\in\mathbb R^n:\langle x,y\rangle\le1
\text{ for all }x\in K\}.
\]
In particular, $\rho_{K^\circ}=1/h_K$.
The intersection body $IK$ of $K$ is defined by
\[
\rho_{IK}(u)=A_K(u),\qquad u\in S^{n-1}.
\]
By Busemann's theorem~\cite{Busemann1949} see also \cite[Corollary 8.1.11]{Gardner}, $IK$ is convex.
Thus $h_{(IK)^\circ}(u)=1/A_K(u)$.

To see how the volume of $(IK)^\circ$ enters BP6, observe that
\[
\max_{u\in S^{n-1}}h_K(u)A_K(u)
=\min\{\lambda>0:K\subseteq\lambda(IK)^\circ\}.
\]
Indeed, the inclusion on the right is equivalent to
$h_K(u)\le\lambda/A_K(u)$ for every $u\in S^{n-1}$. Comparing
the volumes of the two bodies in this inclusion, we obtain
\begin{equation}\label{eq_intro}
    \frac{1}{|K|}\max_{u\in S^{n-1}}h_K(u)A_K(u)
\ge\bigl(|K|^{n-1}|(IK)^\circ|\bigr)^{-1/n}.
\end{equation}
We are thus led to seek an upper bound for the functional
\begin{equation}\label{def:Phi}
	\mathscr P_n(K)=|K|^{n-1}|(IK)^\circ|.
\end{equation}

Using \eqref{transA} we get
\begin{equation}\label{eq:IKaff}
	I(TK)=|\det T|\,T^{-\mathsf T}(IK),
\end{equation}
where $T^{-\mathsf T}=(T^{-1})^{\mathsf T}$. Taking polars, we get
$(I(TK))^\circ=|\det T|^{-1}T(IK)^\circ$, so that
$\mathscr P_n(TK)=\mathscr P_n(K)$. Since
$IB_2^n=\kappa_{n-1}B_2^n$, every ellipsoid $E$ centered at the
origin satisfies
\begin{equation}\label{eq:ballvalue}
	\mathscr P_n(E)=\mathscr P_n(B_2^n)
	=\left(\frac{\kappa_n}{\kappa_{n-1}}\right)^n.
\end{equation}
It is therefore natural to ask whether 
\begin{equation}\label{eq:generalconj}
	\mathscr P_n(K)\le\left(\frac{\kappa_n}{\kappa_{n-1}}\right)^n
\end{equation}
holds for every origin-symmetric convex body $K$ in $\mathbb R^n$.
An affirmative answer in dimension $n$ would imply the conjectured
lower bound in BP6 in that dimension.

The reverse inequality was considered by Thompson~\cite[p.~245,
(7.18), and Problem~7.4.3]{Thompson}, who asked whether
\[
	\mathscr P_n(K)
\ge \left(\frac{\kappa_n}{\kappa_{n-1}}\right)^n.
\]
Mustafaev~\cite[p.~8]{Mustafaev} showed that this inequality fails
in dimension three by considering a rhombic dodecahedron.
In fact, Theorem \ref{thm:polar3} below shows that every origin-symmetric convex
body $K\subset\mathbb R^3$ other than an ellipsoid satisfies
$\mathscr P_3(K)<64/27$.
\subsection*{Main results}

We prove \eqref{eq:generalconj} in dimension three and characterize
the equality cases. 

\begin{theorem}\label{thm:polar3}
	Every origin-symmetric convex body $K$ in $\mathbb R^3$ satisfies
	\begin{equation}\label{eq:polar3}
		|K|^2|(IK)^\circ|\le\frac{64}{27}.
	\end{equation}
	Equality holds if and only if $K$ is an ellipsoid centered at the
	origin.
\end{theorem}

Since $\kappa_2/\kappa_3=3/4$, Theorem~\ref{thm:polar3} yields the
following solution of BP6.

\begin{theorem}\label{thm:bp6}
	Every origin-symmetric convex body $K$ in $\mathbb R^3$ satisfies
	\begin{equation}\label{eq:BP6}
		\max_{u\in S^2}h_K(u)A_K(u)\ge\frac34|K|.
	\end{equation}
	Equality holds if and only if $K$ is an ellipsoid centered at the
	origin.
\end{theorem}

Our third result settles BP8 for arbitrary origin-symmetric
convex bodies in $\mathbb R^3$.

\begin{theorem}\label{thm:bp8intro}
	Let $K$ be an origin-symmetric convex body in $\mathbb R^3$ with
	curvature function $f_K$. If, for some constant $c>0$,
	\begin{equation}\label{eq:BP8}
		f_K(u)=c\,A_K(u)^4,\qquad u\in S^2,
	\end{equation}
	then $K$ is an ellipsoid centered at the origin.
\end{theorem}

 In higher dimensions, we show that \eqref{eq:generalconj} is false for $n\ge5$, even locally around the ball. We also show that in dimensions five, six and seven, the Euclidean ball is neither a maximizer nor a minimizer of $\mathscr P_n.$

\subsection*{Further notation}

We write $d\sigma=d\omega/(n\kappa_n)$ for the rotation-invariant
probability measure on $S^{n-1}$.   The normalized spherical Radon
transform of a continuous  function $f$ on $S^{n-1}$ is defined by
\[
(\mathcal R f)(u)
=\frac{1}{(n-1)\kappa_{n-1}}
\int_{S^{n-1}\cap u^\perp}f(v)\,d\omega_u(v),
\]
where $d\omega_u$ is the usual surface measure on
$S^{n-1}\cap u^\perp$. Thus $\mathcal R 1=1$ and, by rotation
invariance,
\begin{equation}\label{eqn:R-invar}
\int_{S^{n-1}}\mathcal R f\,d\sigma
=\int_{S^{n-1}} f\,d\sigma.
\end{equation}
Polar integration in $u^\perp$ gives
\[
A_K(u)=\kappa_{n-1}\mathcal R(\rho_K^{n-1})(u).
\]

We write $P_{u^\perp}K$ for the orthogonal projection of $K$ onto
$u^\perp$ and $P_j$ for the orthogonal projection in
$L^2(S^{n-1},d\sigma)$ onto the space of spherical harmonics of degree $j$.  We write $\|\cdot\|_2$ and
$\langle\cdot,\cdot\rangle_2$ for the norm and inner product in
$L^2(S^{n-1},d\sigma)$, respectively.
The symbols $\nabla_S$ and $\Delta_S$ denote the spherical gradient
and the Laplace--Beltrami operator, respectively.

\section{An inequality on $SO(3)$}\label{sec:frames}

An $n$-dimensional version of the following inequality was developed
in \cite{RTYZ}. We include a proof in dimension three, where the
argument is particularly simple.

We identify each positively oriented orthonormal frame $(u,v,w)$
in $\mathbb{R}^3$ with the matrix $g\in SO(3)$ whose columns are
$u,v,w$. Throughout this section, $dg$ denotes Haar probability
measure on $SO(3)$, and all function spaces on $SO(3)$ are understood with respect
to this measure. Define two one-parameter families of rotations by
\[
\begin{aligned}
	\Phi_t(u,v,w)&=(u\cos t+v\sin t,-u\sin t+v\cos t,w),\\
	\Psi_t(u,v,w)&=(u,v\cos t+w\sin t,-v\sin t+w\cos t).
\end{aligned}
\]
Both act by right multiplication on $SO(3)$ and hence preserve $dg$.

For $F\in C^1(SO(3))$, let $VF$ denote the derivative of $F$
along the $\Psi$-circles. More precisely, for $g=(u,v,w)$, put
\[
(VF)(g)=\left.\frac{d}{dt}F(\Psi_tg)\right|_{t=0}
=\left.\frac{d}{dt}
F(u,v\cos t+w\sin t,-v\sin t+w\cos t)\right|_{t=0}.
\]
In particular, applying $V$ componentwise to the column vectors $u,v$ and $w$ gives
\[
Vu=0,\qquad Vv=w,\qquad Vw=-v.
\]

We denote by $H^1(SO(3))$ the Sobolev space of functions on $SO(3)$. For $F\in H^1(SO(3))$, we understand $VF$ in the weak sense,
so that
\[
\int_{SO(3)}(VF)\varphi\,dg
=-\int_{SO(3)}F(V\varphi)\,dg
\qquad\text{for all }\varphi\in C^\infty(SO(3)).
\]
For smooth $F$, this identity follows by differentiating
the equality
\[
\int_{SO(3)}(F\varphi)(\Psi_tg)\,dg
=\int_{SO(3)}F(g)\varphi(g)\,dg
\]
at $t=0$ and applying the product rule.

\begin{lemma}\label{lem:frame}
	Let $F\in H^1(SO(3))$ be real-valued. Suppose that, for some
	constant $m$,
	\begin{equation}\label{eq:frame-mean}
		\frac1{2\pi}\int_0^{2\pi}F(\Phi_tg)\,dt=m
		\quad\text{for almost every }g \in SO(3),
	\end{equation}
	and that $F(\Phi_\pi g)=F(g)$ for almost every $g$. Then
	\begin{equation}\label{eq:frame-lemma}
		\int_{SO(3)}(VF)^2\,dg\ge
		\int_{SO(3)}(F-m)^2\,dg.
	\end{equation}
	In particular,
	\begin{equation}\label{eq:frame-quad}
		\int_{SO(3)}\bigl(F^2-(VF)^2\bigr)\,dg\le m^2.
	\end{equation}
\end{lemma}

\begin{proof}
	We first prove the assertion for smooth $F$ and put $f=F-m$.
		The hypothesis gives zero mean for $f$ along the $\Phi$-circles, whereas $V$ differentiates along the $\Psi$-circles. We will construct a function of zero mean on each $\Psi$-circle, preserving the $L^2$ norms of both $f$ and its $V$-derivative. We can then apply Wirtinger's inequality on these circles.

	For every integer $k$, let
	\begin{equation}\label{eq:fourier-coeff}
		f_k(g)=\frac1{2\pi}\int_0^{2\pi}f(\Phi_tg)e^{-ikt}\,dt.
	\end{equation}
	A change of variables shows that
	$f_k(\Phi_tg)=e^{ikt}f_k(g)$. We say that a function $a$ has
	$\Phi$-frequency $k$ if $a(\Phi_tg)=e^{ikt}a(g)$.
	By \eqref{eq:frame-mean}, $f_0=0$. Replacing $t$ by $t+\pi$
	in \eqref{eq:fourier-coeff} and using the half-turn invariance
	of $f$, we obtain $f_k=(-1)^kf_k$. Thus $f_k=0$ for odd $k$.
	Since $f$ is real, $f_{-k}=\overline{f_k}$, and hence
	\begin{equation}\label{eq:fourier-positive}
		f=f_++\overline{f_+}, \qquad \text{where}\qquad
		f_+=\sum_{\substack{k\ge 2\\ k\ \mathrm{even}}}f_k.
	\end{equation}
	
	Functions of distinct $\Phi$-frequencies are orthogonal in
	$L^2(SO(3))$. Indeed, if $a$ and $b$ have frequencies $k$ and
	$\ell$, respectively, then Haar invariance gives
	\[
	\begin{aligned}
		\int_{SO(3)}a\overline b\,dg
		&=\frac1{2\pi}\int_0^{2\pi}\int_{SO(3)}
		a(\Phi_tg)\overline{b(\Phi_tg)}\,dg\,dt\\
		&=\left(\frac1{2\pi}\int_0^{2\pi}e^{i(k-\ell)t}\,dt\right)
		\int_{SO(3)}a\overline b\,dg.
	\end{aligned}
	\]
	The last expression vanishes if $k\ne\ell$. In particular,
	$f_+$ and $\overline{f_+}$ are orthogonal, since their frequencies
	are strictly positive and strictly negative, respectively.
	It follows from \eqref{eq:fourier-positive} that
	\begin{equation}\label{eq:fourier-norm1}
		\|f\|_2^2 = \int_{SO(3)}f^2\,dg=2\int_{SO(3)}|f_+|^2\,dg = 2\| f_+\|_2^2.
	\end{equation}

We next show that if $a$ has $\Phi$-frequency $k$, then $Va$ has only frequencies $k-1$ and $k+1$. Let $da_g$ denote the differential of $a$ at $g=(u,v,w)$. By definition,
\begin{align*}
(Va)(\Phi_tg)
&=\left.\frac{d}{ds}a(\Psi_s\Phi_tg)\right|_{s=0} = \left.\frac{d}{ds} a(\Phi_{t}\Phi_{-t}\Psi_s\Phi_tg) \right|_{s=0} = e^{ikt} \left.\frac{d}{ds} a(\Phi_{-t}\Psi_s\Phi_tg) \right|_{s=0}\\
&=  e^{ikt}  da_g \left(\left.\frac{d}{ds} \Phi_{-t}\Psi_s\Phi_tg \right|_{s=0}\right)
\end{align*}
where the last equality follows from the chain rule.
To compute the derivative on the right-hand side, write $\Phi_tg=(u_t,v_t,w)$, where
$$
u_t=u\cos t+v\sin t,\qquad
v_t=-u\sin t+v\cos t.
$$
A straightforward computation gives
$$
\begin{aligned}
\Phi_{-t}\Psi_s\Phi_tg
=\big(&u_t\cos t-(v_t\cos s+w\sin s)\sin t,\\
&u_t\sin t+(v_t\cos s+w\sin s)\cos t, -v_t\sin s+w\cos s\big).
\end{aligned}
$$
Differentiating with respect to $s$ at $s=0$, we obtain
\[
\left.\frac{d}{ds}\Phi_{-t}\Psi_s\Phi_tg\right|_{s=0}
=(-w\sin t,w\cos t,-v_t) =\cos t\,(0,w,-v)+\sin t\,(-w,0,u).
\]
By linearity of $da_g$, we have
$$
(Va)(\Phi_tg) = e^{ikt}\bigl(\cos t\,da_g(0,w,-v) +\sin t\,da_g(-w,0,u)\bigr).
$$
Since both coefficients are independent of $t$, and $\cos t$ and $\sin t$ contain only frequencies $1$ and $-1$, it follows that $Va$ has only $\Phi$-frequencies $k-1$ and $k+1$.

Applying $V$ term by term to the series for $f_+$, we see that each term $Vf_k$ has only frequencies $k-1$ and $k+1$. Since $k$ is even and $k\geq2$, it follows that $Vf_+$ has only positive odd frequencies.

    As $V$ commutes with complex conjugation,
	\[
	Vf=Vf_++\overline{Vf_+}.
	\]
	The two terms on the right have disjoint sets of frequencies, and are therefore orthogonal.
	Thus,
	\begin{equation}\label{eq:fourier-norm2}
		||Vf||_2^2 = \int_{SO(3)}(Vf)^2\,dg
		=2\int_{SO(3)}|Vf_+|^2\,dg = 2||Vf_+||_2^2.
	\end{equation}
	
	To apply Wirtinger's inequality along the $\Psi$-circles,
	we construct a function $q$ of mean zero on each such circle
	with $\|q\|_2=\|f\|_2$ and $\|Vq\|_2=\|Vf\|_2$.
	Observe that $\Psi_\pi g=(u,-v,-w)$ and
	\begin{equation}\label{eq:fourier-J-actions}
		\Psi_\pi\Phi_t=\Phi_{-t}\Psi_\pi,
		\qquad
		\Psi_\pi\Psi_s=\Psi_s\Psi_\pi.
	\end{equation}
	The first identity shows that composition with $\Psi_\pi$
	reverses $\Phi$-frequencies. Indeed, if $a$
	has frequency $k$, then
	\[
	(a\circ \Psi_\pi)(\Phi_tg)
	=a(\Phi_{-t}\Psi_\pi g)=e^{-ikt}(a\circ \Psi_\pi)(g).
	\]
	Differentiating the second identity in
	\eqref{eq:fourier-J-actions} with respect to $s$ at $s=0$ gives
	\[
	V(a\circ\Psi_\pi)=(Va)\circ\Psi_\pi.
	\]
	Put
	\[
	q=f_+-f_+\circ\Psi_\pi.
	\]
	The two terms have positive and negative even $\Phi$-frequencies,
	respectively. Similarly, the two terms in
	\[
	Vq=Vf_+-(Vf_+)\circ \Psi_\pi
	\]
	have positive and negative odd frequencies, respectively.
	By orthogonality and invariance of Haar measure under $\Psi_\pi$,
	\[
	\begin{aligned}
		\|q\|_2^2
		&=\|f_+\|_2^2+\|f_+\circ\Psi_\pi\|_2^2
		=2\|f_+\|_2^2,\\
		\|Vq\|_2^2
		&=\|Vf_+\|_2^2+\|(Vf_+)\circ\Psi_\pi\|_2^2
		=2\|Vf_+\|_2^2.
	\end{aligned}
	\]
	Combining these identities with \eqref{eq:fourier-norm1}
	and \eqref{eq:fourier-norm2}, we obtain
	\begin{equation}\label{eq:fourier-q-norms}
	        \|q\|_2^2 = \|f\|_2^2, \qquad \|Vq\|_2^2 = \|Vf\|_2^2.    
	\end{equation}
	
	Since $\Psi_\pi^2=\mathrm{Id}$, we have $q\circ \Psi_\pi=-q$. Thus,
	\[
	q(\Psi_{s+\pi}g)=-q(\Psi_sg).
	\]
	In particular,
	\[
	\int_0^{2\pi}q(\Psi_sg)\,ds
	=\int_0^\pi\bigl(q(\Psi_sg)+q(\Psi_{s+\pi}g)\bigr)\,ds=0.
	\]
	For each fixed $g\in SO(3)$, apply Wirtinger's inequality
	to the real and imaginary parts of the $2\pi$-periodic
	function $s\mapsto q(\Psi_sg)$. Since
	\[
	\frac{d}{ds}q(\Psi_sg)=(Vq)(\Psi_sg),
	\]
	we obtain
	\[
	\frac1{2\pi}\int_0^{2\pi}|q(\Psi_sg)|^2\,ds
	\le
	\frac1{2\pi}\int_0^{2\pi}|(Vq)(\Psi_sg)|^2\,ds.
	\]
	Integrating over $SO(3)$ and using Fubini's theorem and the
	invariance of Haar measure under $\Psi_s$, we obtain
	\[
	\begin{aligned}
		\int_{SO(3)}|q(g)|^2\,dg
		&=\frac1{2\pi}\int_0^{2\pi}\int_{SO(3)}
		|q(\Psi_sg)|^2\,dg\,ds\\
		&\le\frac1{2\pi}\int_0^{2\pi}\int_{SO(3)}
		|(Vq)(\Psi_sg)|^2\,dg\,ds\\
		&=\int_{SO(3)}|Vq(g)|^2\,dg.
	\end{aligned}
	\]
	Substituting \eqref{eq:fourier-q-norms} and recalling that
	$f=F-m$ and $Vf=VF$, we obtain \eqref{eq:frame-lemma} for smooth $F$.

    Now assume that $F\in H^1(SO(3))$. Since $C^\infty(SO(3))$ is dense in $H^1(SO(3))$, there exists a sequence of smooth real-valued functions $a_j$ converging to $f=F-m$ in $H^1(SO(3))$. Consider 
$$
b_j(g)=
\frac{a_j(g)+a_j(\Phi_\pi g)}{2}
-\frac1{2\pi}\int_0^{2\pi}a_j(\Phi_tg)\,dt.
$$
Since $\Phi_{2\pi}=\mathrm{Id}$, we have $b_j\circ\Phi_\pi=b_j$. Moreover, $b_j$ is smooth and by periodicity,
$$
\frac1{2\pi}\int_0^{2\pi}b_j(\Phi_tg)\,dt=0.
$$
 Thus $b_j$ satisfies the hypotheses of the lemma with $m=0$.   

 Since $f\circ\Phi_\pi=f$ and $f$ has mean zero along the $\Phi$-orbits, the definition of $b_j$ and the invariance of the $H^1$ norm under right translations give
 \[
\begin{aligned}
\|b_j-f\|_{H^1} &\leq\frac12\|a_j-f\|_{H^1}
+\frac12\|(a_j-f)\circ\Phi_\pi\|_{H^1} +\frac1{2\pi}\int_0^{2\pi}
\|(a_j-f)\circ\Phi_t\|_{H^1}\,dt\\
&=2\|a_j-f\|_{H^1}\to0.
\end{aligned}
\]

Applying the smooth case to $b_j$, we obtain
$
\|b_j\|_2^2\leq\|Vb_j\|_2^2.
$
Since $b_j\to f$ in $H^1(SO(3))$, both $b_j\to f$ and $Vb_j\to Vf$ in $L^2(SO(3))$. Now passing to the limit in the previous inequality gives
\[
\|f\|_2^2\leq\|Vf\|_2^2,
\]
which proves \eqref{eq:frame-lemma}.

	Finally, by Haar invariance and \eqref{eq:frame-mean},
	\[
	\int_{SO(3)} F(g)\,dg
	=\int_{SO(3)}\frac1{2\pi}\int_0^{2\pi}
	F(\Phi_tg)\,dt\,dg=m.
	\]
	Consequently,
	\[
	\int_{SO(3)}(F-m)^2\,dg=\int_{SO(3)}F^2\,dg-m^2.
	\]
	Substitution into \eqref{eq:frame-lemma} gives
	\eqref{eq:frame-quad}.
\end{proof}

\section{The polar intersection-body inequality }\label{sec:polar}

In this section we prove Theorem \ref{thm:polar3}. 
Let $L=(IK)^\circ$.
 Then\[
 \qquad h_L(w)=\frac1{A_K(w)}.
\]
On $SO(3)$, define
\begin{equation}\label{eq:frame-F}
	F(u,v,w)=\rho_K(u)^2h_L(w).
\end{equation}
Since $\rho_K$ and $h_L$ are Lipschitz on $S^2$,
we have $F\in H^1(SO(3))$.

For fixed $w$, the unit vector $u$ traces the circle $S^2\cap w^\perp$
under $\Phi_t$, hence
\[
 \frac1{2\pi}\int_0^{2\pi}F(\Phi_tg)dt
 =h_L(w)\mathcal R(\rho_K^2)(w)
 =\frac{h_L(w)A_K(w)}\pi=\frac1\pi.
\]
The half-turn invariance $F(\Phi_\pi g)=F(g)$ follows
from the origin symmetry of $K$.
Lemma~\ref{lem:frame} therefore gives
\begin{equation}\label{eq:frame-ours}
 \int_{SO(3)}\bigl(F^2-(VF)^2\bigr)\,dg\le\frac1{\pi^2}.
\end{equation}

For fixed $u$, the rotation $\Psi_\theta$ rotates the pair
$(v,w)$ in $u^\perp$. Put
\[
p(\theta)=h_L(w\cos\theta-v\sin\theta).
\]
Since the support function of an orthogonal projection is
the restriction of the support function to the corresponding
subspace, $p$ is the support function of $P_{u^\perp}L$.
Moreover,
\[
F(\Psi_\theta g)=\rho_K(u)^2p(\theta),
\qquad
(VF)(\Psi_\theta g)
=\frac{d}{d\theta}F(\Psi_\theta g)
=\rho_K(u)^2p'(\theta)
\]
for almost every $\theta$ and almost every $g$. By the classical formula for the area of a planar convex body
in terms of its support function (see \cite[p.~71]{BF}),
we have
\begin{equation}\label{eq:planar-area}
 |P_{u^\perp}L|_2
 =\frac12\int_0^{2\pi}\bigl(p(\theta)^2-p'(\theta)^2\bigr)d\theta.
\end{equation}

Since Haar probability measure on $SO(3)$ is obtained by
choosing $u$ uniformly on $S^2$ and then $w$ uniformly on
$S^2\cap u^\perp$, integrating first over the $\Psi$-circle
and then over $u\in S^2$, and using
\eqref{eq:planar-area}, we obtain
\[
\begin{aligned}
	\int_{SO(3)}\bigl(F^2-(VF)^2\bigr)\,dg
	&=\frac1{2\pi}\int_{S^2}\rho_K(u)^4
	\int_0^{2\pi}\bigl(p(\theta)^2-p'(\theta)^2\bigr)
	\,d\theta\,d\sigma(u)\\
	&=\frac1\pi\int_{S^2}\rho_K(u)^4
	|P_{u^\perp}L|_2\,d\sigma(u).
\end{aligned}
\]

Combining with \eqref{eq:frame-ours} yields
\begin{equation}\label{eq:Iupper}
 {\quad
 \int_{S^2}\rho_K(u)^4|P_{u^\perp}L|_2\,d\sigma(u)
 \le\frac1\pi.\quad}
\end{equation}

Define the  centroid body of $K$ by
\begin{equation}\label{eq:centroiddef}
 h_{\Gamma K}(z)=\frac1{|K|}\int_K|\langle x,z\rangle|\,dx.
\end{equation}
Passing to polar coordinates, we obtain
\[
h_{\Gamma K}(z)=\frac{\pi}{|K|}\int_{S^2}\rho_K(u)^4|\langle u,z\rangle|\,d\sigma(u).
\]
The previous equality and the Cauchy projection formula  
\[
 |P_{u^\perp}L|_2=\frac12\int_{S^2}|\langle u,z\rangle|\,dS_L(z)
\]
give
\begin{equation}\label{eq:Imixed}
 \int_{S^2}\rho_K(u)^4|P_{u^\perp}L|_2\,d\sigma(u)
 =\frac{|K|}{2\pi}\int_{S^2}h_{\Gamma K}(z)\,dS_L(z)
 =\frac{3|K|}{2\pi}V(L,L,\Gamma K).
\end{equation}
In the last equality we used the integral representation
of mixed volumes.

Minkowski's first inequality (see \cite[Theorem 7.2.1]{Schneider}) gives
\begin{equation}\label{eq:Mink1}
 V(L,L,\Gamma K)\ge|L|^{2/3}|\Gamma K|^{1/3}.
\end{equation}
By the Busemann-Petty centroid inequality
(see \cite[p.~567, (10.70)]{Schneider}), we have
\begin{equation}\label{eq:centroid-ineq}
	|\Gamma K|\ge\left(\frac38\right)^3|K|,
\end{equation}
with equality if and only if $K$ is an origin-symmetric ellipsoid.

Thus, \eqref{eq:Imixed}--\eqref{eq:centroid-ineq} yield
\begin{equation}\label{eq:Ilower}
 \int_{S^2}\rho_K(u)^4|P_{u^\perp}L|_2\,d\sigma
 (u)\ge\frac9{16\pi}|K|^{4/3}|L|^{2/3}.
\end{equation}
Comparison with \eqref{eq:Iupper} gives
\[
 |K|^{4/3}|L|^{2/3}\le\frac{16}{9},
 \quad\text{hence}\quad
 |K|^2|L|\le\left(\frac{16}{9}\right)^{3/2}
 =\frac{64}{27}.
\]
Equality in the last inequality forces equality in the
Busemann-Petty centroid inequality, and hence $K$ is an
origin-symmetric ellipsoid.

Conversely, by \eqref{eq:ballvalue}, equality holds for every ellipsoid centered at the origin. This completes the proof of Theorem~\ref{thm:polar3}.

\section{The sixth Busemann-Petty problem in $\mathbb R^3$}
\label{sec:BP6}

We now prove Theorem~\ref{thm:bp6}. Set
\[
\Lambda=\max_{u\in S^2}h_K(u)A_K(u).
\]
By \eqref{eq_intro},
\begin{align*}
    \frac{\Lambda}{|K|} \geq \mathscr P_3(K)^{-\frac13} \geq \frac{\kappa_2}{\kappa_3} = \frac{3}{4}
\end{align*}
where we used Theorem~\ref{thm:polar3} in the second inequality. Equality in the above forces equality in Theorem~\ref{thm:polar3} which implies that $K$ is an ellipsoid centered at the origin. Conversely, equality holds for every ellipsoid centered at the origin by the affine invariance of BP6.

\section{The eighth Busemann-Petty problem in dimension three}\label{sec:BP8}

  For $j=1,2,3,\ldots$, define
  \begin{equation}\label{b8:eq:moments-notation}
  	M_j=M_j(K)=\int_{S^2}\rho_K(u)^j\,d\sigma(u).
  \end{equation}
  In particular,
  \[
  M_3=\frac{3}{4\pi}|K|.
  \]
  We also put
  \[
  H=\frac{3|K|}{|\partial K|}.
  \]

  \begin{lemma}\label{lem:b8necessary}
  	Let $K$ be an origin-symmetric convex body in $\R^3$
  	satisfying \eqref{eq:BP8}. Then
  	\begin{equation}\label{b8:eq:upper}
  		\int_{S^2}(\rk-H)[\cR(\rk^2)]^4\ds\le0.
  	\end{equation}
  \end{lemma}
  
  \begin{proof}
  By the integral representation of volume
  (see \cite[p.~276, (5.3)]{Schneider}),
  \[
  \int_{S^2}\hk\dd S_K=3|K|
  \]
  which implies that 
  $$
\int_{S^2} (\hk - H)\dd S_K = 0.
  $$
Using \eqref{eq:BP8} and \begin{equation}\label{b8:eq:section}
  		|K\cap u^\perp|_2=\pi\cR(\rk^2)(u),
  	\end{equation} 
    we see that the surface area measure $dS_K$ is a constant multiple of $[\cR(\rho_K^2)]^4d\sigma$. Therefore,
\[
\int_{S^2}(h_K-H)[\cR(\rho_K^2)]^4\,d\sigma=0.
\]
The result now follows from the inequality $\rk(u)\le\hk(u)$  for $u\in S^{2}$.

  \end{proof}
 
 Since the eighth Busemann-Petty problem  is invariant under invertible linear transformations, we may assume that $K$ is in isotropic position, with the normalization
  \begin{equation}\label{b8:eq:inertia}
  	\frac1{|K|}\int_K xx^{\mathsf T}\dd x=\frac15 I.
  \end{equation}
  We show that under this normalization, the integral in \eqref{b8:eq:upper} is strictly positive unless
  $\rk$ is constant.

  \begin{lemma}\label{lem:b8moments}
  We have
  	\begin{equation}\label{b8:eq:moments}
  		M_5=M_3,\qquad P_2(\rk^5)=0,\qquad
  		M_3\le M_2,\qquad M_3\le1.
  	\end{equation}
  \end{lemma}
  
  \begin{proof}
  	Passing to polar coordinates in \eqref{b8:eq:inertia},
  	we obtain
  	\[
  	\int_{S^2}\rk(u)^5uu^{\mathsf T}\ds(u)
  	=\frac{|K|}{4\pi}I.
  	\]
  	Taking the trace gives
  	\[
  	M_5=\frac{3|K|}{4\pi}=M_3.
  	\]

  	Multiplying both sides of the matrix identity by an arbitrary
  	trace-free symmetric matrix $A$ and taking the trace, we obtain
  	\[
  	\int_{S^2}\rk(u)^5\langle Au,u\rangle\ds(u)
  	=\frac{|K|}{4\pi}\operatorname{tr}A=0,
  	\]
  	where we used the identity
  	$\operatorname{tr}(Auu^{\mathsf T})=\langle Au,u\rangle$. Since the restrictions to $S^2$ of such quadratic forms are precisely the spherical harmonics of degree two, it follows that $P_2(\rk^5)=0$.
  	
  	By H\"older's inequality,
  	\[
  	M_3\le M_2^{2/3}M_5^{1/3}
  	=M_2^{2/3}M_3^{1/3},
  	\]
  	and hence $M_3\le M_2$. Finally, by the monotonicity of
  	power means,
  	\[
  	M_3^{1/3}\le M_5^{1/5}=M_3^{1/5},
  	\]
  	which yields $M_3\le1$.
  \end{proof}

   For brevity, let
  \[
  \alpha=\sqrt{\frac35},\qquad \beta=\sqrt2.
  \]
  
  \begin{lemma}\label{lem:b8bounds}
  	We have
  	\begin{equation}\label{b8:eq:bounds}
  		\alpha\le\rk\le\hk\le\beta,
  		\qquad
  		\cR(\rk^2)\le\sqrt2\,M_3\le\sqrt2\,M_2.
  	\end{equation}
  \end{lemma}

  \begin{proof}
  	Fix $u\in S^2$ and consider the function
  	\[
  	p(t)=\frac{|K\cap(u^\perp+tu)|_2}{|K|}.
  	\]
  	By the origin symmetry of $K$ and the Brunn--Minkowski
  	inequality, $p$ is even, supported on
  	$[-\hk(u),\hk(u)]$, and $\sqrt p$ is concave on this
  	interval. Furthermore, by Fubini's theorem and
  	\eqref{b8:eq:inertia},
  	\[
  	\int_{\R}p(t)\dd t=1,\qquad
  	\int_{\R}t^2p(t)\dd t=\frac15.
  	\]

We will repeatedly use the following simple observation. If $p$ and $q$ are even functions with compact support and equal integrals, then for any $a\geq0$,
\[
\int_{\mathbb R}t^2(p-q)\,dt =2\int_0^\infty(t^2-a^2)(p-q)\,dt.
\]
In particular, if $p-q$ changes its sign at most once on $[0, \infty)$, from positive to negative at $a$, the right-hand side is nonpositive. If the sign change is from negative to positive, the right-hand side is nonnegative. In both cases, the inequality is strict unless $p=q$ almost everywhere.

First, we compare $p$ with the function
\[
q(t)=\frac1{2h_K(u)}\mathbf 1_{[-h_K(u),h_K(u)]}(t).
\]
Since $p$ is nonincreasing on $[0,\hk(u)]$, the function $p-q$ can change sign only from positive to negative on $[0, \infty)$. Hence, by the preceding observation, we have
\[
\frac15
=\int_{\mathbb R}t^2p(t)\,dt
\leq\int_{\mathbb R}t^2q(t)\,dt
=\frac{\hk(u)^2}{3},
\]
which yields that $\hk\geq\alpha$.

  	Next, for $T>0$, define
  	\[
  	q_T(t)=\frac3{2T}\left(1-\frac{|t|}{T}\right)_+^2.
  	\]
    A direct computation gives
    $$
\int_{\R}q_T(t)\dd t=1, \qquad \qquad \int_{\R}t^2q_T(t)\dd t=\frac{T^2}{10}.
    $$
  	Taking $T=\hk(u)$, we see that the function
  	$\sqrt p-\sqrt{q_T}$ is concave on $[0,\hk(u)]$
  	and nonnegative at the right endpoint. Hence $p-q_T$
  	can change sign only from negative to positive on this interval. It follows that
  \[
\frac15
=\int_{\mathbb R}t^2p(t)\,dt
\geq\int_{\mathbb R}t^2q_T(t)\,dt
=\frac{\hk^2}{10}
\]
which implies that $\hk \leq \beta.$

Therefore, $\alpha \leq \hk \leq \beta$ which implies
\[
  	\alpha B_2^3\subseteq K\subseteq\beta B_2^3.
  	\]
In particular,
\[
\alpha\leq\rho_K\leq h_K\leq\beta.
\]

    It remains to establish the bound on $\cR(\rho_K^2)$. By \eqref{b8:eq:section},
  	\[
  	p(0)=\frac{A_K(u)}{|K|}
  	=\frac{3\cR(\rk^2)(u)}{4M_3}
  	\]
    so it suffices to show that $p(0) \leq \frac{3}{2\sqrt{2}}$. Choosing $T=\beta$, we have
\[
\int_{\mathbb R}q_\beta(t)\,dt =1 =\int_{\mathbb R}p(t)\,dt
\]
and
\[
\int_{\mathbb R}t^2q_\beta(t)\,dt
=\frac{\beta^2}{10}
=\frac15
=\int_{\mathbb R}t^2p(t)\,dt.
\]
Suppose that $p(0)>q_\beta(0)$. Since $\hk\leq\beta$, the function $\sqrt p-\sqrt{q_\beta}$ is concave on $[0,\hk]$ and positive at zero. Consequently, $p-q_\beta$ can change sign only from positive to negative on $[0,\hk]$. Moreover, $p-q_\beta\leq0$ for $t>\hk$. Therefore,
\[
\int_{\mathbb R}t^2p(t)\,dt
<
\int_{\mathbb R}t^2q_\beta(t)\,dt,
\]
which is a contradiction. Hence
\[
p(0)\leq q_\beta(0)=\frac{3}{2\sqrt2}.
\]
Therefore, by Lemma~\ref{lem:b8moments},
  	\[
  	\cR(\rk^2)\le\sqrt2\,M_3\le\sqrt2\,M_2.
  	\]
  \end{proof}

  \begin{lemma}\label{lem:b8morebounds}
  	We have
  	\begin{equation}\label{b8:eq:morebounds}
  		\alpha \leq M_1\le1,\qquad
  		\frac34<H\le1,\qquad
  		\frac{|\partial K|}{4\pi}-M_2
  		\ge\frac13\int_{S^2}|\grad\rk|^2\ds.
  	\end{equation}
  \end{lemma}
  
  \begin{proof}
  	Since $d\sigma$ is a probability measure, H\"older's inequality, \eqref{b8:eq:moments}, and \eqref{b8:eq:bounds} give
  	\[
  	\alpha \leq M_1\le M_3^{1/3}\le1.
  	\]

  	Next,  Lemma~\ref{lem:b8bounds}
  	gives
  	\[
  	H=\frac1{|\partial K|}\int_{S^2}\hk\dd S_K
  	\ge\alpha>\frac34.
  	\]
  	On the other hand, the isoperimetric inequality gives
  	\[
  	\frac{|\partial K|}{4\pi}\ge M_3^{2/3}.
  	\]
  	Consequently,
  	\[
  	H\le M_3^{1/3}\le1.
  	\]

  	It remains to prove the last inequality in
\eqref{b8:eq:morebounds}. Recall the well-known
  	 surface area formula (see \cite[Lemma~2.4.3]{Groemer})
  	 \begin{equation}\label{eq:radial-area}
  	 	\frac{|\partial K|}{4\pi}
  	 	=\int_{S^2}\rho_K
  	 	\sqrt{\rho_K^2+ |\nabla_S\rho_K|^2}\,d\sigma.
  	 \end{equation}
  	 
  	 Denoting by $\nu(u)$ the outer unit normal to $K$ at $\rho_K(u)u$,
  	 we have, for almost every $u\in S^2$, by
  	 \cite[(2.4.29)]{Groemer},
  	  \[
  	 \nu(u)=\frac{\rho_K(u)u-\nabla_S\rho_K(u)}
  	 {\sqrt{\rho_K(u)^2+|\nabla_S\rho_K(u)|^2}}.
  	 \]
Moreover, by the definition of the support function,
  	 \[
  	 h_K(\nu(u))=\rho_K(u)\langle u,\nu(u)\rangle.
  	 \]
     	 Thus,   	 
  	  for almost every $u\in S^2$, by
   Lemma~\ref{lem:b8bounds}, we have
  	 \[
  	 \sqrt{1+\frac{|\nabla_S\rho_K(u)|^2}{\rho_K(u)^2}}
  	 =\frac{1}{\langle u,\nu(u)\rangle}
  	 =\frac{\rho_K(u)}{h_K(\nu(u))}
  	 \leq\frac{\beta}{\alpha}
  	 =\sqrt{\frac{10}{3}}<2.
  	 \]
  	 Consequently,
  	 \begin{align*}
  	 	\frac{|\partial K|}{4\pi}-M_2
  	 	&=\int_{S^2}\rho_K^2
  	 	\left(\sqrt{1+\frac{|\nabla_S\rho_K|^2}{\rho_K^2}}-1\right)
  	 	\,d\sigma\\
  	 	&=\int_{S^2}
  	 	\frac{|\nabla_S\rho_K|^2}
  	 	{1+\sqrt{1+\frac{|\nabla_S\rho_K|^2}{\rho_K^2}}}\,d\sigma\\
  	 	&\geq\frac13\int_{S^2}|\nabla_S\rho_K|^2\,d\sigma.
  	 \end{align*}
  	 This completes the proof.

  \end{proof}

   In view of Lemma~\ref{lem:b8necessary}, it suffices to show that the integral in \eqref{b8:eq:upper} is strictly positive whenever $\rho_K$ is nonconstant.
  We shall obtain a lower bound for the integral in \eqref{b8:eq:upper} in terms of the functions
  \[
  \varphi=\rk-M_1,\qquad \psi=\rk^2-M_2.
  \]
  Both functions have mean zero, and so does $\cR\psi$, by \eqref{eqn:R-invar}.
  
  Since
  \[
  \langle\varphi,\psi\rangle_2=M_3-M_1M_2
  \qquad\text{and}\qquad
  M_3=H\frac{|\partial K|}{4\pi},
  \]
  we have
  \begin{equation}\label{b8:eq:constant}
  	M_2(M_1-H)
  	=H\left(\frac{|\partial K|}{4\pi}-M_2\right)
  	-\langle\varphi,\psi\rangle_2.
  \end{equation}
  Put
  \[
  z=\frac{\cR(\rk^2)}{M_2}=1+\frac{\cR\psi}{M_2}.
  \]
  Using the algebraic identity
  \[
  z^4=1+4(z-1)+(z-1)^2(z^2+2z+3),
  \]
  we obtain
  \[
  z^4=1+\frac{4\cR\psi}{M_2}
  +\frac{(\cR\psi)^2}{M_2^2}(z^2+2z+3).
  \]

  Since $z=\cR(\rk^2)/M_2$, multiplying the preceding
  identity by $M_2(\rk-H)$ and integrating over $S^2$ gives
  \begin{align*}
  	&\frac{1}{M_2^3}\int_{S^2}(\rk-H)[\cR(\rk^2)]^4\ds\\
  	&\quad=M_2\int_{S^2}(\rk-H)\ds
  	+4\int_{S^2}(\rk-H)\cR\psi\ds\\
  	&\qquad+\frac{1}{M_2}\int_{S^2}
  	(\rk-H)(\cR\psi)^2(z^2+2z+3)\ds.
  \end{align*}
  By the definition of $M_1$ and \eqref{b8:eq:constant},
  \[
  M_2\int_{S^2}(\rk-H)\ds
  =M_2(M_1-H)
  =H\left(\frac{|\partial K|}{4\pi}-M_2\right)
  -\langle\varphi,\psi\rangle_2.
  \]
  Moreover, since $\rk-H=\varphi+M_1-H$ and $\cR\psi$
  has mean zero, we have
  \[
  \int_{S^2}(\rk-H)\cR\psi\ds
  =\int_{S^2}\varphi\,\cR\psi\ds
  =\langle\varphi,\cR\psi\rangle_2.
  \]
  Consequently,
  \begin{align*}
  	&\frac{1}{M_2^3}\int_{S^2}(\rk-H)[\cR(\rk^2)]^4\ds\\
  	&\quad=H\left(\frac{|\partial K|}{4\pi}-M_2\right)
  	-\langle\varphi,\psi\rangle_2
  	+4\langle\varphi,\cR\psi\rangle_2
  	+\frac{1}{M_2}\int_{S^2}
  	(\rk-H)(\cR\psi)^2(z^2+2z+3)\ds.
  \end{align*}

  To estimate the last term, recall from \eqref{b8:eq:bounds} that $M_2\ge\alpha^2=3/5$ and $0<z\le\sqrt2$.
  Thus
  \[
  0<\frac{z^2+2z+3}{M_2}\le\frac{5+2\sqrt2}{M_2}<16.
  \]
  Since $\rk\ge\alpha>3/4$ by \eqref{b8:eq:bounds} and $H\geq 3/4$ by \eqref{b8:eq:morebounds}, we have
  \[
  (\rk-H)\frac{z^2+2z+3}{M_2}
  \ge 16\left(\frac34-H\right)
  \ge-4(4H-3).
  \]
  Moreover, since $\grad\varphi=\grad\rk$, the gradient estimate
  in \eqref{b8:eq:morebounds} gives
  \[
  H\left(\frac{|\partial K|}{4\pi}-M_2\right)
  \ge\frac H3\|\grad\varphi\|_2^2.
  \]
  Combining these estimates with \eqref{b8:eq:upper}, we obtain
  \begin{equation}\label{b8:eq:Qineq}
  	0\ge\frac{1}{M_2^3}\int_{S^2}(\rk-H)[\cR(\rk^2)]^4\ds
  	\ge Q_H(\varphi,\psi),
  \end{equation}
  where
  \begin{equation}\label{b8:eq:Q}
  		Q_H(\varphi,\psi)=\frac H3\|\grad\varphi\|_2^2
  		-\langle\varphi,\psi\rangle_2
  		+4\langle\varphi,\cR\psi\rangle_2
  		-4(4H-3)\|\cR\psi\|_2^2.
  \end{equation}

  \begin{lemma}\label{b8:lem:harm}
  	Let $\varphi\in H^1(S^2)$ and $\psi\in L^2(S^2)$ be even functions
  	of mean zero.
  	If $3/4\le H\le1$, then
  	\begin{equation}\label{b8:eq:lemma}
  		Q_H(\varphi,\psi)\ge 5\|\varphi\|_2^2-4\|\psi-2\varphi\|_2^2-4\|P_2\psi\|_2^2.
  	\end{equation}
  \end{lemma}
  
  \begin{proof}
  	For fixed $\varphi$ and $\psi$, the left-hand side of \eqref{b8:eq:lemma}
  	is affine in $H$, and the right-hand side is independent of $H$.
  	It therefore suffices to prove the inequality for $H=3/4$ and $H=1$.
  	
  	Let $\varphi_j = P_j \varphi$ and $\psi_j = P_j \psi$ be the components of $\varphi$ and $\psi$, respectively, in the space of spherical harmonics of degree $j$. Since both functions are even and have mean
  	zero, only even degrees $j\ge2$ occur.

  Recall that the eigenvalue of $-\Delta_S$ on the space
  of spherical harmonics of degree $j$ is
  $\lambda_j=j(j+1)$ (see \cite[p.~7, (1.2.9)]{Groemer}).  For even $j\ge2$, the eigenvalue
  	of the spherical Radon transform $\cR$ on the same space
  	is given by (see \cite[Lemma 3.4.7]{Groemer} or \cite[Section~2.2]{ANRYsurvey})
  	\[
  	\gamma_j=(-1)^{j/2}
  	\frac{1\cdot3\cdots(j-1)}{2\cdot4\cdots j}.
  	\]
  	In particular,
  	\[
  	\gamma_2=-\frac12,\qquad \gamma_4=\frac38,
  	\qquad \gamma_6 = -\frac5{16},
  	\]
    and $|\gamma_j|$ is decreasing as $j$ runs through the positive even integers.

  	Let
  	\[
  	A_j=11+\frac{H\lambda_j}{3},\qquad
  	B_j=1+\delta_{j2}-(4H-3)\gamma_j^2,\qquad
  	C_j=\frac{17}{4}-\gamma_j,
  	\]
  	where $\delta_{j2}$ is the Kronecker delta. By orthogonality, the
  	contribution of degree $j$ to the difference between the left- and
  	right-hand sides of \eqref{b8:eq:lemma} is
  	\[
  	A_j\|\varphi_j\|_2^2-4C_j\langle \varphi_j,\psi_j\rangle_2+4B_j\|\psi_j\|_2^2.
  	\]

    Since $0\le4H-3\le1$ and $|\gamma_j|\leq1/2$, we have $A_j, B_j, C_j > 0$. Thus, by the arithmetic–geometric mean and the Cauchy–Schwarz inequality
\[
A_j\|\varphi_j\|_2^2+4B_j\|\psi_j\|_2^2 \geq4\sqrt{A_jB_j}\|\varphi_j\|_2\|\psi_j\|_2 \geq4C_j\langle\varphi_j,\psi_j\rangle_2,
\]
provided that we can show $D_j(H):=A_jB_j-C_j^2\geq0.$

Indeed, for even $j\geq6$, we have $A_j \geq A_6$ since $\lambda_j \geq \lambda_6$, $B_j \geq B_6$ and $C_j \leq C_6$ since $0\le4H-3\le1$ and $|\gamma_j| \leq -\gamma_6$. Thus, $D_j(H) \geq D_6(H)$. It therefore remains to verify that $D_j(H)\geq0$ for $j=2,4,6$ at $H=3/4$ and $H=1$.

  	For $j=2$, substituting $\lambda_2=6$ and $\gamma_2=-1/2$ gives
  	\[
  	D_2(3/4)=\frac{39}{16},\qquad D_2(1)=\frac3{16}.
  	\]
  	Similarly, since $\lambda_4=20$ and $\gamma_4=3/8$, we obtain
  	\[
  	D_4(3/4)=\frac{63}{64},\qquad D_4(1)=\frac16.
  	\]

Finally, since $\lambda_6=42$ and $\gamma_6=-5/16$, we obtain
\[
D_6(3/4)=\frac{175}{256},
\qquad
D_6(1)=\frac{223}{128}.
\]

  Thus every degree contributes a nonnegative quantity.
  Summing over all even $j\ge2$ and using Parseval's identity
  together with the formula
  \[
  \int_{S^2}|\grad\varphi|^2\ds
  =\sum_{\substack{j\ge2\\ j\ \mathrm{even}}}
  \lambda_j\|\varphi_j\|_2^2,
  \]
  we obtain \eqref{b8:eq:lemma}. The latter formula follows for smooth $\varphi$ by
  integration by parts (see \cite[p.~7, (1.2.8)]{Groemer})
  and Parseval's identity. The general case follows by
  approximating $\varphi$ in $H^1(S^2)$ by smooth even
  functions of mean zero.
  \end{proof}

  To estimate two negative terms in \eqref{b8:eq:lemma}, we use the bounds on $\rho_K$ and $M_1$, together with the identity $P_2(\rho_K^5)=0$ that follows from the isotropic normalization.
  
  \begin{lemma}\label{b8:lem:errors}
  	Let $\varphi=\rk-M_1$ and $\psi=\rk^2-M_2$. If $\varphi\not\equiv0$, then
  	\begin{align}
  		\|\psi-2\varphi\|_2^2+\|P_2\psi\|_2^2
<\frac54\|\varphi\|_2^2.
  	\end{align}    
  \end{lemma}
  
  \begin{proof}

First, we observe that
\[
  	\begin{aligned}
  		\varphi(\rk+M_1-2)
  		&=(\rk-M_1)(\rk+M_1)-2\varphi\\
  		&=\rk^2-M_1^2-2\varphi\\
  		&=\psi-2\varphi+M_2-M_1^2.
  	\end{aligned}
  	\]
Since both $\varphi$ and $\psi$ have mean zero, 
\[
\psi-2\varphi=(I-P_0)
[\varphi(\rho_K+M_1-2)]
\]
as $I$ is the identity operator and $P_0$ is the orthogonal projection onto constant functions. Since $I-P_0$ is an orthogonal projection,
\[
\|\psi-2\varphi\|_2
\leq\|\varphi(\rho_K+M_1-2)\|_2.
\]
By Lemmas~\ref{lem:b8bounds} and \ref{lem:b8morebounds},
\[
2\alpha-2
\leq\rho_K+M_1-2
\leq\beta-1.
\]
Since $\beta-1<2(1-\alpha)$, we obtain
\[
\|\psi-2\varphi\|_2^2
<4(1-\alpha)^2\|\varphi\|_2^2.
\]
To estimate $\|P_2\psi\|_2^2$, consider
\[
G(t)=t^2-\frac3{10}t^5.
\]
Since $P_2$ annihilates constants and $\rho_K^5$, we have
\[
P_2\psi=P_2[G(\rho_K)-G(M_1)].
\]
We note that $G$ is strictly concave on $[\alpha,\beta]$, since
$
G''(t)=2-6t^3<0
$
on this interval. Thus, 
\[
\frac{G(t)-G(s)}{t-s}
=\int_0^1G'((1-r)s+rt)\,dr
\]
is decreasing in each variable since $G'$ is decreasing. 
Thus, for \(t\in[\alpha,\beta]\), \(s\in[\alpha,1]\), and \(t\neq s\),
\[
\frac{G(\beta)-G(1)}{\beta-1}
\leq\frac{G(t)-G(s)}{t-s}
\leq G'(\alpha).
\]
Since
\[
\frac{G(\beta)-G(1)}{\beta-1}
=\frac{\sqrt2-11}{10}>-1
\]
and
\[
G'(\alpha)= 2\alpha - \frac32 \alpha^4=2\alpha-\frac{27}{50}>1,
\]
it follows that
\[
-\left( 2\alpha-\frac{27}{50}\right)
\leq\frac{G(t)-G(s)}{t-s}
\leq 2\alpha-\frac{27}{50}
\]
and thus,
\[
|G(t)-G(s)|\leq \left(2\alpha-\frac{27}{50}\right)|t-s|,
\]
with strict inequality whenever $t\neq s$.
Applying the latter inequality with $t = \rk$ and $s = M_1$, and using that $P_2$ is the orthogonal projection, we obtain
\[
\|P_2\psi\|_2^2
\leq\|G(\rho_K)-G(M_1)\|_2^2 \leq \left(2\alpha-\frac{27}{50}\right)^2\|\varphi\|_2^2.
\]
Combining the two estimates gives
\[
\|\psi-2\varphi\|_2^2+\|P_2\psi\|_2^2
< \left(4(1-\alpha)^2 + \left(2\alpha-\frac{27}{50}\right)^2 \right)\|\varphi\|_2^2 <\frac54\|\varphi\|_2^2
\]
where the last inequality can be checked directly since $\alpha=\sqrt{3/5}$. This completes the proof.

  \end{proof}

  To finish the proof of Theorem \ref{thm:bp8intro}, suppose that $\rk$ is nonconstant. Then $\varphi\not\equiv0$.
  Since $\rk$ is even and Lipschitz, $\varphi$ and $\psi$ are even
  functions in $H^1(S^2)$ of mean zero. Moreover, $3/4<H\le1$ by
  \eqref{b8:eq:morebounds}. Applying Lemmas~\ref{b8:lem:harm}
  and~\ref{b8:lem:errors}, we obtain
  \[
   	Q_H(\varphi,\psi)
  	\ge 5\|\varphi\|_2^2-4\|\psi-2\varphi\|_2^2-4\|P_2\psi\|_2^2
  	>\left(5-4\cdot\frac54\right)\|\varphi\|_2^2=0.
   \]
  This contradicts \eqref{b8:eq:Qineq}. Hence $\rk$ is constant.  Undoing the linear transformation shows that
  the original body is an origin-symmetric ellipsoid.

  \section{The polar intersection-body functional in higher dimensions}
  \label{sec:dimensions}
  
  Theorem~\ref{thm:polar3} raises the question of whether
  \[
  \mathscr P_n(K)=|K|^{n-1}|(IK)^\circ|
  \le \mathscr P_n(B_2^n)
  =\left(\frac{\kappa_n}{\kappa_{n-1}}\right)^n
  \]
  holds for every origin-symmetric convex body $K$ in $\mathbb R^n$.
   In every dimension $n\ge5$, we construct counterexamples
  to the inequality arbitrarily close to the ball.

  \begin{theorem}\label{thm:2var}
  	Let $n\ge3$ and let $f\in C^\infty(S^{n-1})$ be even. For sufficiently
  	small $|\varepsilon|$, the radial function
  	\[
  	\rho_{K_\varepsilon}(u)=1+\varepsilon f(u)
  	\]
  	defines a smooth, strictly convex, origin-symmetric body $K_\varepsilon$.
  	Let $f_\ell$ denote the spherical harmonic component of $f$ of
  	degree $\ell$. For even $\ell=2k\ge2$, put
  	\begin{equation}\label{eq:gamma}
  		\gamma_{2k}^{(n)}
  		=(-1)^k\prod_{s=1}^k\frac{2s-1}{n+2s-3}
  	\end{equation}
  	and
  	\begin{equation}\label{eq:bcoef}
  		c_{n,\ell}
  		=1+(n-1)\bigl(n+1-\ell(\ell+n-2)\bigr)
  		\bigl(\gamma_\ell^{(n)}\bigr)^2.
  	\end{equation}
  	Then
  	\begin{equation}\label{eq:variation-general}
  		\frac{\mathscr P_n(K_\varepsilon)}{\mathscr P_n(B_2^n)}
  		=1+\frac{n(n-1)}2\,\varepsilon^2
  		\sum_{\substack{\ell\ge2\\ \ell\ \mathrm{even}}}
  		c_{n,\ell}\|f_\ell\|_2^2+O_f(\varepsilon^3).
  	\end{equation}
  	In particular, if $f$ is a spherical harmonic of even degree
  	$\ell\ge2$, then
  	\begin{equation}\label{eq:variation}
  		\frac{\mathscr P_n(K_\varepsilon)}{\mathscr P_n(B_2^n)}
  		=1+\frac{n(n-1)}2\,c_{n,\ell}\varepsilon^2
  		\int_{S^{n-1}}f^2\,d\sigma+O_f(\varepsilon^3).
  	\end{equation}
  \end{theorem}
  
  \begin{proof}
  	As $\varepsilon\to0$, the map $u\mapsto(1+\varepsilon f(u))u$
  	converges in $C^2$ to the standard embedding of $S^{n-1}$ in
  	$\mathbb R^n$. Hence $K_\varepsilon$ is a convex body with positive principal
  	curvatures for all sufficiently small $|\varepsilon|$. Since $f$ is even, this body is symmetric
  	about the origin.

  	We may assume that $\int_{S^{n-1}} f\,d\sigma=0$. Indeed, if
  	$m=\int_{S^{n-1}} f\,d\sigma$, then
  	\[
  	1+\varepsilon f
  	=(1+\varepsilon m)
  	\left(1+\frac{\varepsilon}{1+\varepsilon m}(f-m)\right).
  	\]
  	Since $\mathscr P_n$ is invariant under dilations and
  	$(\varepsilon/(1+\varepsilon m))^2=\varepsilon^2+O_f(\varepsilon^3)$,
  	we can use $f-m$ instead of $f$.
  	
  	Polar integration in each central hyperplane gives
  $$
  		\frac{\rho_{IK_\varepsilon}}{\kappa_{n-1}}
  		=\mathcal R\bigl((1+\varepsilon f)^{n-1}\bigr)
  		=1+\varepsilon r_1+\varepsilon^2 r_2+O_f(\varepsilon^3),
$$
  	where
  	\[
  	r_1=(n-1)\mathcal R f,\qquad
  	r_2=\frac{(n-1)(n-2)}2\,\mathcal R(f^2).
  	\]
  	By \eqref{eqn:R-invar}, we have
  	\[
  \int_{S^{n-1}} r_1\,d\sigma=0,\qquad
  \int_{S^{n-1}} r_2\,d\sigma=\frac{(n-1)(n-2)}2\|f\|_2^2.
  	\]
  	
  	To compute the volume of $(IK_\varepsilon)^\circ$, we need the
  	corresponding expansion of the support function. We claim that
  	\begin{equation}\label{eq:support-radial-exp}
  		\frac{h_{IK_\varepsilon}}{\kappa_{n-1}}
  		=1+\varepsilon r_1
  		+\varepsilon^2\left(r_2+\frac12|\nabla_S r_1|^2\right)
  		+O_f(\varepsilon^3).
  	\end{equation}

  	Indeed, put
  	\[
  	r=\frac{\rho_{IK_\varepsilon}}{\kappa_{n-1}}
  	=1+\varepsilon r_1+\varepsilon^2r_2+O_f(\varepsilon^3).
  	\]
  	Since $r=\mathcal R((1+\varepsilon f)^{n-1})$ is a polynomial
  	in $\varepsilon$ with smooth coefficients, this expansion
  	holds in $C^2(S^{n-1})$.
  	
  	Fix $u\in S^{n-1}$ and let $v\in S^{n-1}$ be a point at
  	which the maximum
  	\[
  	\frac{h_{IK_\varepsilon}(u)}{\kappa_{n-1}}
  	=\max_{v\in S^{n-1}}r(v)\langle u,v\rangle
  	\]
  	is attained. Clearly, $\langle u,v\rangle>0$.
  	Since the spherical gradient of the function
  	$v\mapsto r(v)\langle u,v\rangle$ vanishes at the
  	maximizing point and $\nabla_S \langle u,v\rangle =u-\langle u,v\rangle v$, we have
  	\[
  	\langle u,v\rangle\nabla_S r(v)
  	+r(v)\bigl(u-\langle u,v\rangle v\bigr)=0.
  	\]
  	Consequently,
  	\[
  	u=\langle u,v\rangle
  	\left(v-\frac{\nabla_S r(v)}{r(v)}\right).
  	\]
  	Taking norms and using $\nabla_S r(v)\perp v$, we obtain
  	\[
  	\langle u,v\rangle
  	=\left(1+\frac{|\nabla_S r(v)|^2}{r(v)^2}\right)^{-1/2}
  	=1+O_f(\varepsilon^2).
  	\]
  	It follows that
  	\[
  	v-u=\varepsilon\nabla_S r_1(v)+O_f(\varepsilon^2).
  	\]
  	In particular, $|v-u|=O_f(|\varepsilon|)$. Since $r_1$ is
  	smooth, we therefore have
  	\[
  	v-u=\varepsilon\nabla_S r_1(u)+O_f(\varepsilon^2).
  	\]
  	
  	By Taylor's formula,
  	\begin{align*}
  		r_1(v)
  		&=r_1(u)+\langle\nabla_S r_1(u),v-u\rangle
  		+O_f(|v-u|^2)\\
  		&=r_1(u)+\varepsilon|\nabla_S r_1(u)|^2
  		+O_f(\varepsilon^2),\\
  		r_2(v)&=r_2(u)+O_f(|\varepsilon|).
  	\end{align*}
  	Moreover,
  	\[
  	\langle u,v\rangle
  	=1-\frac12|v-u|^2
  	=1-\frac{\varepsilon^2}{2}|\nabla_S r_1(u)|^2
  	+O_f(\varepsilon^3).
  	\]
  	Combining these estimates, we obtain
  $$
  		\frac{h_{IK_\varepsilon}(u)}{\kappa_{n-1}}
  		=r(v)\langle u,v\rangle
  		=1+\varepsilon r_1(u)
  		+\varepsilon^2\left(r_2(u)
  		+\frac12|\nabla_S r_1(u)|^2\right)
  		+O_f(\varepsilon^3),
  $$
  	which proves \eqref{eq:support-radial-exp}.
  	All remainder estimates are uniform in $u$ by compactness
  	of $S^{n-1}$.

  	We now expand the two volume factors in $\mathscr P_n(K_\varepsilon)$.
  	Since $f$ has mean zero, polar integration gives
  	\begin{equation}\label{eq:variation-vol}
  		\frac{|K_\varepsilon|}{\kappa_n}
  		=\int_{S^{n-1}}(1+\varepsilon f)^n\,d\sigma
  		=1+\frac{n(n-1)}2\,\varepsilon^2\|f\|_2^2
  		+O_f(\varepsilon^3).
  	\end{equation}
  	
  	By Taylor's formula and  \eqref{eq:support-radial-exp}, we obtain
  	\begin{align*}
  		\left(\frac{h_{IK_\varepsilon}}{\kappa_{n-1}}\right)^{-n}
  		=1-n\varepsilon r_1
  		-n\varepsilon^2\left(r_2+\frac12|\nabla_S r_1|^2\right)
  		\quad+\frac{n(n+1)}2\varepsilon^2 r_1^2
  		+O_f(\varepsilon^3).
  	\end{align*}
  	Recalling that $\rho_{(IK_\varepsilon)^\circ}
  	=1/h_{IK_\varepsilon}$ and using polar integration, we obtain
  	\begin{align*}
  		\frac{|(IK_\varepsilon)^\circ|}{\kappa_n/\kappa_{n-1}^n}
  		&=\int_{S^{n-1}}
  		\left(\frac{h_{IK_\varepsilon}}{\kappa_{n-1}}\right)^{-n}
  		\,d\sigma\\
  		&=1+\frac{n\varepsilon^2}{2}
  		\left((n+1)\|r_1\|_2^2
  		-2\int_{S^{n-1}}r_2\,d\sigma
  		-\|\nabla_S r_1\|_2^2\right)
  		+O_f(\varepsilon^3),
  	\end{align*}
  	where we used that $r_1$ has zero mean.

  	Multiplying this expansion by the $(n-1)$st power of
  	\eqref{eq:variation-vol} and substituting $r_1=(n-1)\mathcal R f$
  	and $\int_{S^{n-1}} r_2\,d\sigma=\frac{(n-1)(n-2)}2\|f\|_2^2$, we get
  	\[
  	\frac{\mathscr P_n(K_\varepsilon)}{\mathscr P_n(B_2^n)}
  	=1+\frac{n(n-1)}2\,\varepsilon^2 Q_n(f)+O_f(\varepsilon^3),
  	\]
  	where
  	\[
  	Q_n(f)=\|f\|_2^2+(n-1)
  	\left((n+1)\|\mathcal R f\|_2^2-\|\nabla_S\mathcal R f\|_2^2\right).
  	\]
  	
  	It remains to express $Q_n(f)$ in terms of the spherical harmonic
  	components of $f$. For every even $\ell\ge2$, we have
  	\[
  	\mathcal R f_\ell=\gamma_\ell^{(n)}f_\ell,\qquad
  	-\Delta_S f_\ell=\ell(\ell+n-2)f_\ell
  	\]
  	(see \cite[Section~2.2]{ANRYsurvey} and
  	\cite[p.~7, (1.2.9)]{Groemer}, respectively).
  	By integration by parts and Parseval's identity,
  	\[
  	\|\nabla_S\mathcal R f\|_2^2
  	=\sum_{\substack{\ell\ge2\\ \ell\ \mathrm{even}}}
  	\ell(\ell+n-2)\bigl(\gamma_\ell^{(n)}\bigr)^2\|f_\ell\|_2^2.
  	\]
  	Applying Parseval's identity to the other two terms in $Q_n(f)$
  	gives
  	\[
  	Q_n(f)=\sum_{\substack{\ell\ge2\\ \ell\ \mathrm{even}}}
  	c_{n,\ell}\|f_\ell\|_2^2,
  	\]
  	which proves \eqref{eq:variation-general}. If $f$ is a spherical
  	harmonic of degree $\ell$, only the term of degree $\ell$ remains,
  	giving \eqref{eq:variation}.
  \end{proof}

  \begin{corollary} 
  	\label{cor:highfalse}
  	For every $n\ge5$ there are origin-symmetric
  convex	bodies $K$ arbitrarily close to $B_2^n$ for which
  	\begin{equation}\label{eq:highfalse}
  		|K|^{n-1}|(IK)^\circ|
  		>\left(\frac{\kappa_n}{\kappa_{n-1}}\right)^n.
  	\end{equation}
  	More precisely, let $f$ be any nonzero spherical harmonic of degree
  	eight when $n=5$ or of degree four when $n\ge6$. Then the body
  	with radial function $1+\varepsilon f$ satisfies \eqref{eq:highfalse}
  	for all sufficiently small nonzero $\varepsilon$.
  \end{corollary}
  
  \begin{proof}
  	By \eqref{eq:variation}, it suffices to find an even degree $\ell$
  	for which $c_{n,\ell}>0$.
  	
  	In dimension five, \eqref{eq:gamma} and \eqref{eq:bcoef} give
  	\[
  	c_{5,4}=-\frac38,\qquad c_{5,6}=-\frac{11}{64}.
  	\]
  	The sign changes at degree eight. Indeed, $\gamma_8^{(5)}=7/128$, so
  	\[
  	c_{5,8}
  	=1+4(6-88)\left(\frac7{128}\right)^2
  	=\frac{39}{2048}>0.
  	\]
  	Thus, for a spherical harmonic $f$ of degree eight, the coefficient
  	of $\varepsilon^2$ in \eqref{eq:variation} is
  	$(195/1024)\|f\|_2^2$.
  	
  	For $n\ge6$, degree four already suffices. Substituting
  	$\gamma_4^{(n)}=3/((n-1)(n+1))$ in \eqref{eq:bcoef} gives
  	\begin{align*}
  		c_{n,4}
  		=1-\frac{9(3n+7)}{(n-1)(n+1)^2}
  		=\frac{(n-6)(n^2+7n+14)+20}{(n-1)(n+1)^2}>0.
  	\end{align*}
  	In either case the coefficient of $\varepsilon^2$ in
  	\eqref{eq:variation} is strictly positive whenever $f\not\equiv0$.
  	Thus \eqref{eq:highfalse} holds for all sufficiently small nonzero
  	$\varepsilon$.  
  \end{proof}
  
 \begin{corollary}\label{cor:neither567}
For $n=5,6,7$, the Euclidean ball is neither a maximizer nor a
minimizer of $\mathscr P_n$ among origin-symmetric convex bodies in
$\mathbb R^n$. 
\end{corollary}

  \begin{proof}
  	By Corollary~\ref{cor:highfalse}, it remains to find $K$ such that
  	$\mathscr P_n(K)<\mathscr P_n(B_2^n)$. For $n=5$, take
  	$\rho_{K_\varepsilon}=1+\varepsilon Y_4$, where $Y_4$ is a nonzero
  	spherical harmonic of degree four on $S^4$. Since $c_{5,4}=-3/8$,
  	\eqref{eq:variation} gives the desired inequality for all sufficiently
  	small nonzero $\varepsilon$.
  	
  		For $n=6,7$, take the cross-polytope
  	\[
  	K=B_1^n=\left\{x\in\mathbb R^n:
  	\sum_{i=1}^n|x_i|\le1\right\}
  	\]
  	and put $D=|B_1^{n-1}|(IK)^\circ$. Since
  	$A_K(e_i)=|B_1^{n-1}|$, we have $h_D(e_i)=1$ for every $i$,
  	so $D\subset[-1,1]^n$. 	Put
  	\[
  	\Delta=\{x\in\mathbb R^n:1\ge x_1\ge\cdots\ge x_n\ge0\}.
  	\]
  	The images of $\Delta$ under sign changes and permutations
  	of the coordinates partition $[-1,1]^n$ into $2^n n!$
  	congruent simplices with pairwise disjoint interiors.
  	Since $D\subset[-1,1]^n$ is invariant under these transformations,
  	we have
  	\[
  	|D|=2^n n!\,|D\cap\Delta|
  	\qquad\text{and}\qquad
  	2^n=|[-1,1]^n|=2^n n!\,|\Delta|.
  	\]
  	Thus, we obtain
  	\[
  	\frac{|D|}{2^n}=\frac{|D\cap\Delta|}{|\Delta|}.
  	\]
  The simplex $\Delta$ has vertices $v_0=0$ and
  $v_i=e_1+\cdots+e_i$, $1\le i\le n$.
  Indeed, setting $x_{n+1}=0$, we can write every $x\in\Delta$
  as a convex combination
  \[
  x=(1-x_1)v_0+\sum_{i=1}^n(x_i-x_{i+1})v_i.
  \]
  	
  	To estimate $|D\cap\Delta|$, we cut $\Delta$ by a hyperplane
  	through $v_3$ such that only three vertices lie strictly on
  	the side containing the origin. For this purpose, let $a$
  	consist of the first $n$ entries of $(12,6,6,4,2,2,1)$.
  	We claim that
  	\[
  	h_D(a)\le\langle a,v_3\rangle=24.
  	\]
  	
  	Write $r_b(t)=(1+b^2t^2)^{-1}$. By homogeneity and the
  	section formula for $B_1^n$~\cite[Theorem~3.2]{K},
  	\begin{equation}\label{eq:cross-support}
  		\frac1{h_D(a)}
  		=\frac{A_K(a/|a|)}{|a|\,|B_1^{n-1}|}
  		=\frac2\pi\int_0^\infty\prod_{j=1}^n r_{a_j}(t)\,dt.
  	\end{equation}
  	Since $\sum_{j=5}^n a_j^2\le9$, the elementary inequality
  	$1+x\le e^x$ gives
  	\[
  	\prod_{j=5}^n r_{a_j}(t)
  	=\prod_{j=5}^n\frac1{1+a_j^2t^2}
  	\ge\exp\left(-t^2\sum_{j=5}^n a_j^2\right)
  	\ge e^{-9t^2}\ge1-9t^2.
  	\]

  	Consequently,
  	\[
  	8\prod_{j=1}^n r_{a_j}
  	\ge 8(1-9t^2)r_{12}r_6^2r_4.
  	\]
  	A partial fraction decomposition in the variable $t^2$ gives
  	\[
  	8(1-9t^2)r_{12}r_6^2r_4
  	=17r_{12}-2r_6-6r_6^2-r_4.
  	\]
  	Since
  	\[
  	\int_0^\infty r_b(t)\,dt
  	=\frac{\pi}{2b}, \quad\mbox{and}\quad \int_0^\infty r_b(t)^2\,dt
  	=\frac{\pi}{4b}, \qquad\mbox{for } b>0,
  	\]
  	it follows from \eqref{eq:cross-support} that
  	\[
  	\frac8{h_D(a)}
  	\ge\frac{17}{12}-\frac26-\frac6{12}-\frac14
  	=\frac13,
  	\]
  	which proves the claim.
  	
  	Put $s_i=\langle a,v_i\rangle$, $0\le i\le n$. Then
  	$s_0,\ldots,s_n$ are the first $n+1$ entries of
  	$(0,12,18,24,28,30,32,33)$. Applying the formula for the
  	volume of a simplex cut by a half-space~\cite[Theorem~2.2]{Lasserre}
  	in barycentric coordinates, we obtain
  	\[
  		\frac{|D|}{2^n}
  		\le\frac{|\{x\in\Delta:\langle a,x\rangle\le24\}|}{|\Delta|}
  		=\sum_{i=0}^n
  		\frac{(24-s_i)_+^n}
  		{\displaystyle\prod_{\substack{0\le j\le n\\j\ne i}}(s_j-s_i)}
  		=\sum_{i=0}^2
  		\frac{(24-s_i)^n}
  		{\displaystyle\prod_{\substack{0\le j\le n\\j\ne i}}(s_j-s_i)}
  		=:V_n,
  	\]
  where $x_+=\max\{x,0\}$. In particular,
  	\[
  	V_6=\frac{48}{35}-\frac35+\frac3{70}=\frac{57}{70},
  	\qquad
  	V_7=\frac{384}{385}-\frac{12}{35}+\frac3{175}
  	=\frac{1293}{1925}.
  	\]
  	
  	Since $|K|=2^n/n!$ and $|B_1^{n-1}|=n|K|/2$, we have
  	\[
  	\mathscr P_n(K)=\frac{n!}{n^n}|D|.
  	\]
  	Thus, by \eqref{eq:ballvalue},
  	\[
  	\frac{\mathscr P_n(K)}{\mathscr P_n(B_2^n)}
  	\le n!\left(\frac{2\kappa_{n-1}}{n\kappa_n}\right)^n V_n
  	=\begin{cases}
  		6!\left(\dfrac{16}{15\pi}\right)^6
  		\dfrac{57}{70}<1,&n=6,\\[6pt]
  		7!\left(\dfrac5{16}\right)^7
  		\dfrac{1293}{1925}<1,&n=7,
  	\end{cases}
  	\]
  	where we used $\pi>31/10$ for $n=6$.
    \end{proof}

    \begin{remark}
        During the preparation of this manuscript, we became aware that Aahan Chatterjee and Valentio Iverson obtained, with the assistance of LLM, an affirmative answer to Thompson's question in all sufficiently large dimensions $n \geq N$, for some $N$. Our Corollary~\ref{cor:neither567} shows that any such threshold $N$ must satisfy $N \geq 8.$
    \end{remark}

 \bigskip

\subsection*{AI Declaration} A.~Zvavitch thanks OpenAI for providing him with free access
to ChatGPT for Academic Researchers during the revision of
this paper. The authors used ChatGPT to explore possible proof strategies,
develop the proofs, test their ideas, check their mathematical
arguments, and improve the exposition.


\begin{thebibliography}{99}
	
	\bibitem{ANRY}
	M. A. Alfonseca, F. Nazarov, D. Ryabogin and V. Yaskin,
	\emph{A solution to the fifth and the eighth Busemann-Petty problems
		in a small neighborhood of the Euclidean ball}, Adv. Math.
	\textbf{390} (2021), 107920.
	
	
	\bibitem{ANRYsurvey}
	M. A. Alfonseca, F. Nazarov, D. Ryabogin and V. Yaskin,
	\emph{Analysis and geometry near the unit ball: proofs,
		counterexamples, and open questions},
	in Harmonic Analysis and Convexity,
	Adv. Anal. Geom. \textbf{9},
	De Gruyter, Berlin, 2023, 445--468.
	
	
	\bibitem{BF}
	T. Bonnesen and W. Fenchel,
	\emph{Theory of Convex Bodies},
	BCS Associates, Moscow, Idaho, 1987.
	
\bibitem{BP1956}
H. Busemann and C. M. Petty,
\emph{Problems on convex bodies}, Math. Scand. \textbf{4} (1956),
88--94. 

\bibitem{Busemann1949}
H. Busemann, \emph{A theorem on convex bodies of the Brunn--Minkowski
type}, Proc. Natl. Acad. Sci. USA \textbf{35} (1949), 27--31.


 


\bibitem{Gardner}
R. J. Gardner, \emph{Geometric Tomography}, 2nd ed., Cambridge
University Press, 2006.

\bibitem{Groemer}
H. Groemer,
\emph{Geometric Applications of Fourier Series and Spherical
	Harmonics}, Encyclopedia of Mathematics and its Applications,
vol.~61, Cambridge University Press, Cambridge, 1996.



\bibitem{K}
A. Koldobsky, \emph{Fourier Analysis in Convex Geometry},
Mathematical Surveys and Monographs, vol.~116,
American Mathematical Society, Providence, RI, 2005.

\bibitem{Lasserre}
J. B. Lasserre, \emph{Volume of slices and sections of the simplex in
closed form}, Optim. Lett. \textbf{9} (2015), 1263--1269.

\bibitem{Lutwak1991a}
E. Lutwak,
\emph{On some ellipsoid formulas of Busemann, Furstenberg and Tzkoni,
	Guggenheimer, and Petty}, J. Math. Anal. Appl.
\textbf{159} (1991), 18--26.

\bibitem{Lutwak1991b}
E. Lutwak,
\emph{Extended affine surface area}, Adv. Math.
\textbf{85} (1991), 39--68.

\bibitem{Mustafaev}
Z. Mustafaev,
\emph{On Busemann surface area of the unit ball in Minkowski spaces},
J. Inequal. Pure Appl. Math. \textbf{7} (2006), no.~1, Art.~19,
1--10.



\bibitem{RTYZ}
D. Ryabogin, K. Tatarko, V. Yaskin and A. Zvavitch,
\emph{A characterization of the Euclidean ball by the surface areas
of its central sections}, preprint.
\bibitem{Schneider}
R. Schneider, \emph{Convex Bodies: The Brunn--Minkowski Theory},
2nd expanded ed., Cambridge University Press, 2014.


\bibitem{Thompson}
A. C. Thompson,
\emph{Minkowski Geometry},
Encyclopedia of Mathematics and its Applications, vol.~63,
Cambridge University Press, Cambridge, 1996.
 
\end{thebibliography}
\end{document}